\documentclass[a4paper,11pt]{article}

\usepackage[T1]{fontenc}
\usepackage[utf8]{inputenc}
\usepackage{lmodern}
\usepackage[text={6.5in,9.0in},centering]{geometry}
\usepackage{microtype}
\usepackage{amsmath,amssymb,amsthm}
\usepackage{xcolor}
\usepackage{authblk}
\usepackage{amsrefs}
\usepackage[
colorlinks=true,
linkcolor=blue,
citecolor=blue,
urlcolor=blue,
pdfauthor={Juan J. Jiménez},
pdftitle={Uniqueness for the multiplicative stochastic heat equation with Lévy white noise on Euclidean space}
]{hyperref}
\renewcommand{\PrintDOI}[1]{\href{https://doi.org/#1}{doi:\nolinkurl{#1}}}

\def\ArxivLink arXiv:#1\relax{\href{https://arxiv.org/abs/#1}{\nolinkurl{arXiv:#1}}}

\numberwithin{equation}{section}
\theoremstyle{plain}
\newtheorem{theorem}{Theorem}[section]
\newtheorem{corollary}[theorem]{Corollary}

\newcommand{\R}{\mathbb{R}}
\newcommand{\Rd}{\mathbb R^d}
\newcommand{\E}{\mathbb{E}}
\newcommand{\Prob}{\mathbb{P}}
\newcommand{\ind}{\mathbf 1}
\newcommand{\Ntil}{\widetilde N}
\newcommand{\dd}{\mathrm d}
\newcommand{\dx}{\,\dd x}
\newcommand{\dy}{\,\dd y}
\newcommand{\ds}{\,\dd s}
\newcommand{\dt}{\,\dd t}
\newcommand{\Rz}{\mathbb R_*}
\newcommand{\cP}{\mathcal P}
\newcommand{\as}{\Prob\text{-a.s.}}
\allowdisplaybreaks[1]

\title{Uniqueness for the multiplicative stochastic heat equation\\
	with L\'evy white noise on $\Rd$}
\author{Juan J. Jim\'enez\thanks{Email:
		\href{mailto:juj0003@auburn.edu}{juj0003@auburn.edu}}}
\affil{Department of Mathematics and Statistics\\
	Auburn University, Auburn, AL 36849, USA}
\date{}

\begin{document}
	\maketitle
	\begin{abstract}
		We prove uniqueness among all predictable mild solutions of the
		stochastic heat equation on $\Rd$ with a globally Lipschitz
		coefficient and multiplicative pure-jump L\'evy white noise, under the
		integrability condition on the L\'evy measure in \cite{Chong}.
		No moment or growth conditions are imposed on the solutions.
		In dimension $d=1$ no further assumption on the noise is needed,
		while for $d\ge2$ we assume a regularity condition on the L\'evy
		measure near zero that covers a large class of L\'evy noises,
		for instance $\alpha$-stable noise with $0<\alpha<\min\{2,1+2/d\}$
		and jumps of either sign.
	\end{abstract}


	\vspace{1mm}


	\section{Introduction}\label{sec:introduction}
	We study uniqueness for the stochastic heat equation on $(0,\infty)\times\Rd$,
	\begin{equation}\label{eq:she}
	 \partial_t u(t,x)=\tfrac12\Delta u(t,x)
	 +\sigma(u(t,x))\,\dot\Lambda(t,x),\qquad u(0,\cdot)=u_0.
	\end{equation}
	Here $d\ge1$ and $\sigma:\R\to\R$ is globally Lipschitz with constant $L$.
	The space-time L\'evy white noise $\dot\Lambda$ is the formal derivative
	of the homogeneous L\'evy basis
	\begin{equation}\label{eq:basis}
	 \Lambda(\dd s,\dd y)=b\ds\dy
	 +\int_{|z|\le1}z\,\Ntil(\dd s,\dd y,\dd z)
	 +\int_{|z|>1}z\,N(\dd s,\dd y,\dd z).
	\end{equation}
	Here $b\in\R$ and $N$ is a Poisson random measure on
	$(0,\infty)\times\Rd\times\Rz$, where $\Rz=\R\setminus\{0\}$.
	Its intensity is $\mu(\dd s,\dd y,\dd z)=\dd s\,\dd y\,\nu(\dd z)$,
	where $\nu$ is a L\'evy measure on $\Rz$. Write $\Ntil=N-\mu$.

	We work on a filtered probability space
	$(\Omega,\mathcal F,(\mathcal F_t)_{t\ge0},\Prob)$ satisfying the usual
	conditions. The random measure $N$ is adapted, and its restriction to
	$(t,\infty)\times\Rd\times\Rz$ is independent of $\mathcal F_t$ for each $t\ge0$.
	Let $\cP=\sigma\{A\times(s,t]:0\le s<t,\ A\in\mathcal F_s\}$.
	Predictability means measurability with respect to
	$\cP\otimes\mathcal B(\Rd)$ for $H(s,y)$ \cite{ChongVolterra}*{p.~1017}
	and $\cP\otimes\mathcal B(\Rd)\otimes\mathcal B(\Rz)$ for $H(s,y,z)$
	\cite{Chong}*{p.~2264}.

	\medskip
	\noindent\textbf{Chong's condition.}
	As in \cite{Chong}*{(2.2) and assumptions A4--A5}, choose $p,q$ such that
	\[
	 0<p\le2,\qquad p<1+\frac2d,\qquad
	 \frac{p}{2+2/d-p}<q\le p.
	\]
	We assume that
	\begin{equation}\label{eq:nu}
	 \int_{|z|\le1}|z|^p\,\nu(\dd z)
	 +\int_{|z|>1}|z|^q\,\nu(\dd z)<\infty .
	\end{equation}
	If $p<1$, assume also that $b=\int_{|z|\le1}z\,\nu(\dd z)$.

	\medskip
	\noindent\textbf{Mild solutions.}
	Let $\mathcal Z_t=(0,t)\times\Rd$ and $g_t(x)=(2\pi t)^{-d/2}e^{-|x|^2/(2t)}$
	for $t>0$. Set $g_t=0$ for $t\le0$. Let $u_0$ be a locally finite signed
	measure with $(g_t*|u_0|)(x)<\infty$ for all $t>0$ and $x\in\Rd$.
	A mild solution of \eqref{eq:she} is a real-valued predictable field $u$
	such that, for each $t>0$ and $x\in\Rd$, the stochastic integral below
	exists and
	\begin{equation}\label{eq:mild}
	 u(t,x)=(g_t*u_0)(x)+
	 \int_{\mathcal{Z}_t}g_{t-s}(x-y)\sigma(u(s,y))\,\Lambda(\dd s,\dd y)
	 \qquad\as
	\end{equation}
	We use the integral of Chong and Kl\"uppelberg \cite{CKl}*{Section~2, (2.3)}.
	Let $\mathcal E$ denote the simple predictable integrands $\xi(s,y)$
	with bounded space-time support. For predictable $H(s,y)$, the Daniell mean is
	\[
	 \|H\|_{\Lambda,0}=\sup_{\xi\in\mathcal E,\,|\xi|\le|H|}
	 \E\left[1\wedge\left|\int \xi\,\dd\Lambda\right|\right].
	\]
	If $\|H-\xi_n\|_{\Lambda,0}\to0$ for some $\xi_n\in\mathcal E$,
	we write $H\in L^{1,0}(\Lambda)$ and define $\int H\,\dd\Lambda$
	as the limit in probability of $\int \xi_n\,\dd\Lambda$.
	We extend integrands by zero outside their domains and set
	$\inf\varnothing=\infty$.

	\medskip
	\noindent\textbf{Previous results.}
	Chong's condition ensures that \eqref{eq:she} has a mild solution
	on $\Rd$ for globally Lipschitz $\sigma$ and $u_0(\dd x)=f(x)\dx$
	with $f\in L^\infty(\Rd)$. This follows from
	\cite{Chong}*{Example~2.1 and Theorem~3.1} since
	$|g_t*u_0|\le\|f\|_\infty$ and $g_t\le 2^{d/2}g_{2t}$.

	If $K>0$ and $\nu(\{|z|>K\})>0$, then on $\Rd$ almost surely every
	time interval of positive length contains infinitely many jumps
	with $|z|>K$, so there is no first such jump. Chong instead removes
	jumps with $|z|>M(1+|y|^k)$, where $M\ge1$ and $k>d/q$
	\cite{Chong}*{(3.4) and (3.6)}. When $q<p$, this introduces the factor
	$(1+|y|^k)^{p-q}$ in the $L^p$ estimate \cite{Chong}*{(3.7)}.
	As a result, the estimate allows faster spatial growth at each
	Picard iteration \cite{Chong}*{p.~2274}. Chong proved uniqueness
	only among mild solutions that are limits of Picard iterates up to
	stopping times \cite{Chong}*{Theorem~3.6}. Uniqueness among all
	mild solutions remained open.

	For $\sigma(r)=\beta r$, $\beta>0$, Berger, Chong and Lacoin
	\cite{BCL}*{Theorem~2.6} proved existence of a mild solution.
	In \cite{BCL}*{Theorem~2.8}, they proved uniqueness up to modification
	among predictable mild solutions satisfying the integrability condition
	in \cite{BCL}*{(2.10)}. Their proof of uniqueness uses the linearity
	of $\sigma$ \cite{BCL}*{Section~8.6, (8.28)}.
	Their results extend to noise with jumps of either sign
	\cite{BCL}*{Section~3.3, p.~2233}.
	For large jumps, they require only the logarithmic moment condition
	$\int_{|z|>1}(\log |z|)^{d/2}\,\nu(\dd z)<\infty$ \cite{BCL}*{(1.15)}.
	This condition can hold even if the integral over $|z|>1$ in
	\eqref{eq:nu} is infinite for every $q>0$. For general globally
	Lipschitz $\sigma$ and bounded initial data, it remains open whether
	the conditions on $\nu$ in \cite{BCL}*{Theorem~2.8} ensure that
	\eqref{eq:she} has a unique predictable mild solution up to
	modification.

	The uniqueness results of Mytnik \cite{Mytnik}*{Theorem~1.6} and
	Yang and Zhou \cite{YZ}*{Definition~1.1(i) and Theorem~1.5} concern
	a different setting. Both papers treat nonnegative solutions with
	$\sigma(r)=r^{1/\alpha}$, $r\ge0$, and $\alpha$-stable noise without
	negative jumps. For $\alpha>1$, this coefficient is not Lipschitz at
	zero, so Theorem~\ref{thm:main} does not cover this case.

	For $1<\alpha<\min\{2,1+2/d\}$, Mytnik proved uniqueness in law.
	His proof uses $\sigma(r)^\alpha=r$ to show that the solution
	satisfies the martingale problem for super-Brownian motion with
	stable branching \cite{Mytnik}*{(1.8) and p.~195}.

	For $d=1$ and $1<\alpha<\sqrt5-1$, Yang and Zhou
	\cite{YZ}*{Remark~1.6(iii)} proved pathwise uniqueness for
	$\sigma(r)=r^{1/\alpha}$. If two nonnegative weak solutions have the
	same finite initial measure and are driven by the same noise, then
	almost surely they agree for every $t>0$ and Lebesgue-almost every
	$x\in\R$.
	Their general hypotheses include a nondecreasing, $\beta$-H\"older
	continuous coefficient with $\beta$ satisfying \cite{YZ}*{(1.7)}.
	They use the monotonicity assumption (C4) in the proof of
	\cite{YZ}*{(4.22)}.

	For the stochastic wave equation in dimensions $d=1,2$ with globally
	Lipschitz $\sigma$, Balan \cite{BalanWave}*{Theorem~2.7} proved
	existence of a mild solution driven by \eqref{eq:basis}. Her assumptions
	include $\int_{|z|>1}|z|^q\,\nu(\dd z)<\infty$ for some $q>0$.
	Jim\'enez \cite{Jimenez}*{Theorem~3.1 and (59)} proved existence and
	uniqueness up to modification. No moment condition on large jumps
	is needed. For $d=1$, $\nu$ may be any L\'evy measure.
	For $d=2$, one assumes $\int_{|z|\le1}|z|^p\,\nu(\dd z)<\infty$
	for some $0<p<2$ and, if $p<1$, $b=\int_{|z|\le1}z\,\nu(\dd z)$.

	Bod\'o, Cox, Jakubowski and Riedle \cite{BCJR}*{Theorem~4.2} proved
	uniqueness up to indistinguishability for c\`adl\`ag mild solutions of
	stochastic evolution equations in Hilbert spaces driven by arbitrary
	cylindrical L\'evy processes. They require a globally Lipschitz
	noise coefficient in the Hilbert--Schmidt norm. On $L^2(\Rd)$,
	multiplication by $\sigma(u)$ is Hilbert--Schmidt only if
	$\sigma(u)=0$ almost everywhere, so their theorem does not apply
	directly to \eqref{eq:she}.

	\medskip
	\noindent\textbf{Main result.}
	To our knowledge, uniqueness among all predictable mild solutions of
	the stochastic heat equation \eqref{eq:she} on $\Rd$ remained open
	for a general globally Lipschitz coefficient $\sigma$, even for
	$\alpha$-stable L\'evy noise.
	We prove uniqueness up to modification without imposing moment or
	growth conditions on the solutions. For $d=1$, the assumptions on the
	noise are exactly those in Chong's existence theorem
	\cite{Chong}*{Theorem~3.1}. For $d\ge2$, we also assume
	\eqref{eq:comparison}.
	In particular, for $\alpha$-stable noise, uniqueness holds for every
	$0<\alpha<\min\{2,1+2/d\}$ (Corollary~\ref{cor:stable}).

	For $a,r>0$, set $M_a(r)=\int_{\Rz}(|z|\wedge r)^a\,\nu(\dd z)$.
	\begin{theorem}\label{thm:main}
	Assume Chong's condition and let $\sigma$ be globally Lipschitz.
	If $d=1$, we need no further assumption on $\nu$.
	If $d\ge2$, assume that for some $a\in[p,1+2/d)$ and $C<\infty$,
	\begin{equation*}\tag{M}\label{eq:comparison}
	 M_a(r)\le C r^{a-2}M_2(r),\qquad 0<r\le1.
	\end{equation*}
	Then any two mild solutions $u,v$ of \eqref{eq:she} on the same filtered space
	with the same noise and initial measure satisfy $\Prob\{u(t,x)=v(t,x)\}=1$
	for every $t>0$ and $x\in\Rd$.
	\end{theorem}

	For $d\ge2$, the conclusion of Theorem~\ref{thm:main} also holds
	without \eqref{eq:comparison} if
	\begin{equation}\label{eq:onesided}
	 p\le1,\qquad b=\int_{|z|\le1}z\,\nu(\dd z),\qquad
	 \big(\nu((-\infty,0))=0\ \text{or}\ \nu((0,\infty))=0\big).
	\end{equation}

	\medskip
	\noindent\textbf{Stable noise.}
	Let $0<\alpha<\min\{2,1+2/d\}$ and
	\begin{equation}\label{eq:stable}
	 \nu(\dd z)=(c_+\ind_{\{z>0\}}+c_-\ind_{\{z<0\}})|z|^{-1-\alpha}\,\dd z,
	 \qquad c_\pm\ge0,\quad c=c_++c_->0.
	\end{equation}
	Choose $q<\alpha<p$ close enough to $\alpha$ to satisfy Chong's
	condition, with $p<1$ if $\alpha<1$. This is possible since
	$\alpha/(2+2/d-\alpha)<\alpha$ and the sum in \eqref{eq:nu} equals
	$c/(p-\alpha)+c/(\alpha-q)$. For $a>\alpha$,
	\[
	 M_a(r)=c\left(\frac1{a-\alpha}+\frac1\alpha\right)r^{a-\alpha}.
	\]
	Taking $a=p$ and $a=2$ gives \eqref{eq:comparison} with $a=p$.

	For $\alpha<1$ we take $b=\int_{|z|\le1}z\,\nu(\dd z)$, so the
	noise is the uncompensated sum of jumps. For $\alpha\ge1$ the
	uniqueness result holds for any $b\in\R$. When $\alpha>1$,
	$b=-\int_{|z|>1}z\,\nu(\dd z)$ corresponds to compensating all jumps.

	\begin{corollary}\label{cor:stable}
	Let $0<\alpha<\min\{2,1+2/d\}$ and let $\sigma$ be globally Lipschitz.
	Assume \eqref{eq:stable} and, if $\alpha<1$, $b=\int_{|z|\le1}z\,\nu(\dd z)$.
	Then any two mild solutions of \eqref{eq:she} on the same filtered
	space with the same noise and initial measure are modifications
	of each other on $(0,\infty)\times\Rd$.
	\end{corollary}

	Corollary~\ref{cor:stable} also covers truncated and exponentially
	tempered stable noise, with $b$ computed from the corresponding
	L\'evy measure when $\alpha<1$.

	\medskip
	\noindent\emph{Idea of the proof.}
	Let $u$ and $v$ be two mild solutions of \eqref{eq:she} driven by the
	same noise and with the same initial measure. Since $\sigma$ is
	Lipschitz, a contraction argument in a weighted $L^p$ space would give
	$u=v$ if the weighted $p$-th moment of $u-v$ were known to be finite.
	However, we assume nothing about the moments of $u$ and $v$, and when
	$q<p$ the large jumps of the noise need not have finite $p$-th moments.

	To obtain a finite weighted moment, we use the fact that the stochastic
	integral in \eqref{eq:mild} exists for both solutions. Fix $T>0$ and
	let $G$ be the difference of the two integrands at $(T,0)$. By the
	integrability criterion of Chong and Kl\"uppelberg
	\cite{CKl}*{Theorem~4.1 and Remark~4.4}, the absolute drift and the
	truncated second moment of the jumps associated with $G$ are
	almost surely integrable. We stop when the sum of their integrals
	over $\mathcal Z_t$ reaches a fixed level or when $|G(t,y)z|$
	exceeds that level at an atom $(t,y,z)$ of $N$. For each $0<S<T$,
	$\sigma(u)-\sigma(v)$ has a finite weighted $p$-th moment on
	$\mathcal Z_S$ before this stopping time.

	To handle the large jumps, we follow Chong \cite{Chong}*{Lemma~3.2}
	and also stop at the first jump whose absolute size exceeds a level
	that grows polynomially in the spatial variable. Before this time,
	we can replace the noise by a truncated noise with finite $p$-th moments.
	The stochastic convolution against the truncated noise is a contraction
	in the weighted space when we include the factor $e^{-\lambda t}$ in
	the weight and take $\lambda$ large enough. This gives
	$\sigma(u)=\sigma(v)$ almost everywhere before both stopping times.
	Letting both stopping times tend to infinity and then $S\uparrow T$,
	we conclude from \eqref{eq:mild} that $u$ and $v$ are modifications
	of each other.

	The spatial part of the weight is a heat kernel. When $q<p$, its
	Gaussian decay absorbs the factor $(1+|y|^k)^{p-q}$ that prevents
	Chong's Picard estimate from preserving the same bound on spatial
	growth \cite{Chong}*{(3.7) and p.~2274}.

	\section{Proof of Theorem~\ref{thm:main}}\label{sec:proof}

	Let $u$ and $v$ be two mild solutions of \eqref{eq:she} on the same
	filtered probability space with the same noise and initial measure.
	Fix $T>0$ and set $U=u-v$ and $D=\sigma(u)-\sigma(v)$.
	For each $(t,x)\in(0,T]\times\Rd$,
	\begin{equation}\label{eq:diff}
	 U(t,x)=\int_{\mathcal Z_t}g_{t-s}(x-y)D(s,y)\,\Lambda(\dd s,\dd y)
	 \qquad\as,\qquad |D(t,x)|\le L|U(t,x)|.
	\end{equation}

	For a predictable integrand $H(s,y,z)$ on $\mathcal Z_T\times\Rz$
	with $\E\int |H|^r\,\dd\mu<\infty$, \cite{CDH19}*{Lemma~A.2, parts 2 and 3}
	gives
	\begin{equation}\label{eq:poisson}
	 \E\left|\int H\,\dd Q_r\right|^r
	 \le C_r\,\E\int |H|^r\,\dd\mu,\qquad
	 Q_r=\begin{cases}
	 N,&0<r<1,\\
	 \Ntil,&1\le r\le2.
	 \end{cases}
	\end{equation}

	\medskip
	\noindent\emph{Step 1.}
	For $0<s\le T$, set $G(s,y)=g_{T-s}(y)D(s,y)$. Taking $(t,x)=(T,0)$
	in \eqref{eq:diff} shows that $G\in L^{1,0}(\Lambda)$.

	Let $\chi(z)=z\ind_{\{|z|\le1\}}$. For $h\in\R$ and $a>0$, put
	\[
	 \Phi_a(h)=\int_{\Rz}(1\wedge|hz|^a)\,\nu(\dd z),\qquad
	 B(h)=bh+\int_{\Rz}\big(\chi(hz)-h\chi(z)\big)\,\nu(\dd z).
	\]
	Set $A=|B(G)|+\Phi_2(G)$. By \cite{CKl}*{Theorem~4.1 and Remark~4.4},
	\begin{equation}\label{eq:terminal}
	 \int_{\mathcal{Z}_T} A(s,y)\ds\dy<\infty\qquad\as
	\end{equation}

	For $0\le t\le T$ and integers $m\ge1$, set
	\[
	 \mathcal A_t:=\int_{\mathcal Z_t}A(s,y)\ds\dy,\qquad
	 N_t^{(m)}=\int_{(0,t]\times\Rd\times\Rz}
	 \ind_{\{|G(s,y)z|>m\}}\,N(\dd s,\dd y,\dd z).
	\]
	The process $\mathcal A$ is adapted and, by \eqref{eq:terminal},
	almost surely continuous. Thus
	\[
	 \rho_m^{(1)}=\inf\{t\in[0,T]:\mathcal A_t\ge m\}
	\]
	is a stopping time and $\mathcal A_{T\wedge\rho_m^{(1)}}\le m$.
	By \cite{CDH19}*{p.~166, proof of Lemma~A.2, part~3} and
	$\nu\{z:|Gz|>1\}\le\Phi_2(G)\le A$,
	\[
	 \E N_{T\wedge\rho_m^{(1)}}^{(1)}
	 =\E\int_{\mathcal Z_T\times\Rz}
	 \ind_{\{s\le\rho_m^{(1)},\,|Gz|>1\}}\,\dd\mu
	 \le \E \mathcal A_{T\wedge\rho_m^{(1)}}\le m.
	\]
	On $\{\mathcal A_T<m\}$, $\rho_m^{(1)}=\infty$. Hence, by
	\eqref{eq:terminal}, $N_T^{(1)}<\infty\ \as$
	Since each $N^{(m)}$ is adapted and right-continuous,
	\[
	 \rho_m^{(2)}=\inf\{t\in[0,T]:N_t^{(m)}\ge1\},\qquad
	 \rho_m=\rho_m^{(1)}\wedge\rho_m^{(2)}
	\]
	are stopping times. Since $N_T^{(1)}<\infty$, we have $N_T^{(m)}\downarrow0$.
	Together with \eqref{eq:terminal}, this gives $\rho_m\uparrow\infty\ \as$

	For $0<t\le T$ and any bounded Borel function $\varphi\colon\mathcal Z_t\to\R$,
	$\varphi G\in L^{1,0}(\Lambda)$ by \cite{CKl}*{Theorem~2.3}. Set
	\[
	 I_t(\varphi)=\int_{\mathcal Z_t}\varphi(s,y)G(s,y)\,\Lambda(\dd s,\dd y),
	 \qquad
	 B_m(h)=B(h)+\int_{1<|hz|\le m}hz\,\nu(\dd z).
	\]
	On $\{t<\rho_m\}$,
	\begin{equation}\label{eq:stop}
	 I_t(\varphi)=\int_{\mathcal Z_t}\ind_{\{s\le\rho_m\}}\varphi B_m(G)\ds\dy
	 +\int_{\mathcal Z_t\times\Rz}\ind_{\{s\le\rho_m,\ |Gz|\le m\}}\varphi Gz\,\dd\Ntil
	 \qquad\as
	\end{equation}
	To prove \eqref{eq:stop}, set
	\[
	 E_j=\{(s,y,\omega):|y|\le j,\ |G(s,y,\omega)|\le j\},\qquad
	 G_j=G\ind_{E_j},\qquad \psi=\varphi\ind_{\{s\le\rho_m\}}.
	\]
	The definitions of $B$ and $B_m$ give
	\[
	 B_m(G_j)=bG_j+\int_{\Rz}G_jz
	 \big(\ind_{\{|G_jz|\le m\}}-\ind_{\{|z|\le1\}}\big)\,\nu(\dd z).
	\]
	It follows from \eqref{eq:basis} and $\Ntil=N-\mu$ that
	\begin{align*}
	 \int_{\mathcal Z_t}\!\psi G_j\,\dd\Lambda
	 &=b\int_{\mathcal Z_t}\!\psi G_j\ds\dy
	 +\int_{\mathcal Z_t\times\Rz}\!\ind_{\{|z|\le1\}}\psi G_jz\,\dd\Ntil
	 +\int_{\mathcal Z_t\times\Rz}\!\ind_{\{|z|>1\}}\psi G_jz\,\dd N\\
	 &=\int_{\mathcal Z_t}\!\psi B_m(G_j)\ds\dy
	 +\int_{\mathcal Z_t\times\Rz}\!\ind_{\{|G_jz|\le m\}}\psi G_jz\,\dd\Ntil
	 +\int_{\mathcal Z_t\times\Rz}\!\ind_{\{|G_jz|>m\}}\psi G_jz\,\dd N
	 \quad\as
	\end{align*}
	On $\{t<\rho_m\}$, we have $N_t^{(m)}=0$ since $t<\rho_m^{(2)}$.
	Thus $|G_j(s,y)z|\le |G(s,y)z|\le m$ at every atom $(s,y,z)$ of $N$
	with $0<s<t$, so
	\[
	 \int_{\mathcal Z_t\times\Rz}\ind_{\{|G_jz|>m\}}\psi G_jz\,\dd N=0
	 \qquad\as
	\]
	By the stopping property \cite{BichtelerJacod83}*{p.~5, (2.22)},
	\[
	 \ind_{\{t<\rho_m\}}\int_{\mathcal Z_t}\psi G_j\,\dd\Lambda
	 =\ind_{\{t<\rho_m\}}\int_{\mathcal Z_t}\varphi G_j\,\dd\Lambda
	 \qquad\as
	\]
	Since
	\[
	 |B_m(G)|\le m A,\qquad
	 \int_{|Gz|\le m}|Gz|^2\,\nu(\dd z)\le m^2 A ,
	\]
	and $\mathcal A_{T\wedge\rho_m}\le\mathcal A_{T\wedge\rho_m^{(1)}}\le m$, we obtain
	\[
	 \int_{\mathcal Z_t}\ind_{\{s\le\rho_m\}}|B_m(G)|\ds\dy\le m^2,\qquad
	 \int_{\mathcal Z_t\times\Rz}\ind_{\{s\le\rho_m,\ |Gz|\le m\}}|Gz|^2\,\dd\mu\le m^3.
	\]
	Letting $j\to\infty$ gives \eqref{eq:stop} by \cite{CKl}*{Theorem~2.3},
	dominated convergence for the drift and the $L^2$ isometry for the
	compensated integral.

	\medskip
	\noindent\emph{Step 2.}
	Fix $0<S<R<T$ and $1<\kappa<R/S$. Set
	\[
	 a_t=R-\kappa t,\qquad w_\lambda(t,x)=e^{-\lambda t}g_{a_t}(x),
	 \qquad 0\le t\le S,\quad\lambda\ge0.
	\]
	For $0<s<t<S$ put $r=t-s$, $P=a_t+r=a_s-(\kappa-1)r$ and
	$\theta=a_t/P$. Completing the square gives
	\begin{align}
	 K_\lambda(t,x;s,y)
	 &:=\frac{w_\lambda(t,x)}{w_\lambda(s,y)}g_r(x-y)
	 = e^{-\lambda r}\frac{g_P(y)}{g_{a_s}(y)}g_{r\theta}(x-\theta y)
	 \notag\\
	 &\le C e^{-\lambda r-cr|y|^2}g_{r\theta}(x-\theta y).
	 \label{eq:k}
	\end{align}
	Indeed, $a_S\le P\le a_s\le R$, so $a_S/R\le\theta\le1$ and
	$1/P-1/a_s=(\kappa-1)r/(Pa_s)\ge(\kappa-1)r/R^2$.

	Write $w_\lambda(t,x)g_r(x-y)D(s,y)=\varphi_\lambda(t,x;s,y)G(s,y)$, where
	\[
	 \varphi_\lambda(t,x;s,y)=\frac{w_\lambda(t,x)g_r(x-y)}{g_{T-s}(y)}.
	\]
	We set $K_\lambda(t,x;s,y)=\varphi_\lambda(t,x;s,y)=0$ for $s\ge t$.
	For $s<t$, we have $a_t+\kappa r=R-\kappa s\le (R/T)(T-s)$,
	so Cauchy--Schwarz gives
	\begin{equation}\label{eq:cauchy-schwarz}
	 \frac{|y|^2}{T-s}\le\frac RT
	 \left(\frac{|x|^2}{a_t}+\frac{|x-y|^2}{\kappa r}\right).
	\end{equation}
	By \eqref{eq:cauchy-schwarz} and $e^{-\lambda t}\le1$,
	\[
	 \varphi_\lambda(t,x;s,y)
	 \le\left(\frac{T-s}{2\pi a_t r}\right)^{d/2}
	 \exp\!\left[-\left(1-\frac RT\right)\frac{|x|^2}{2a_t}
	            -\left(1-\frac{R}{\kappa T}\right)\frac{|x-y|^2}{2r}\right].
	\]
	Since $0<a_S\le a_t\le R<T$ and $\kappa>1$,
	\begin{equation}\label{eq:phi}
	 \varphi_\lambda(t,x;s,y)\le C r^{-d/2} e^{-c|x|^2-c|x-y|^2/r},
	\end{equation}
	where $C,c>0$ do not depend on $\lambda$.

	To estimate the integral with respect to $\Ntil$ in \eqref{eq:stop},
	we need $\Phi_a(G)\le C(1+A)$ for some $p\le a\le2$ with $a<1+2/d$.
	For $d=1$, take $a=2$. For $d\ge2$ and $|h|\ge1$,
	\eqref{eq:comparison} at $r=1/|h|$ gives
	\[
	 \Phi_a(h)=|h|^a M_a(1/|h|)
	 \le C |h|^2 M_2(1/|h|)=C\Phi_2(h).
	\]
	For $|h|<1$, we have $\Phi_a(h)\le\Phi_p(1)<\infty$
	by $a\ge p$ and \eqref{eq:nu}.

	Under \eqref{eq:onesided}, take $a=1$. Then
	\[
	 |B(h)|=\left|\int_{|hz|\le1}hz\,\nu(\dd z)\right|
	 =\int_{|hz|\le1}|hz|\,\nu(\dd z).
	\]
	Thus $\Phi_1(h)=|B(h)|+\nu(\{z:|hz|>1\})\le |B(h)|+\Phi_2(h)$.

	Since $\Phi_a(G)\le C(1+A)$, for $m\ge1$ we have
	\begin{equation}\label{eq:mark}
	 \int_{|Gz|\le m}|Gz|^a\,\nu(\dd z)
	 \le m^a\Phi_a(G)\le C_m(1+A).
	\end{equation}
	Let $\varphi\colon\mathcal Z_t\to\R$ be a bounded Borel function
	with bounded spatial support. By \eqref{eq:stop},
	\begin{equation}\label{eq:weighted}
	 \E\big[\ind_{\{t<\rho_m\}}|I_t(\varphi)|^a\big]
	 \le C_m\E\int_{\mathcal{Z}_t}\ind_{\{s\le\rho_m\}}|\varphi|^a(1+A)\ds\dy .
	\end{equation}
	For $1\le a\le2$, apply \eqref{eq:poisson} and \eqref{eq:mark} to
	the compensated integral in \eqref{eq:stop}. For the drift, apply
	H\"older's inequality with respect to
	$\ind_{\{s\le\rho_m\}}|B_m(G)|\ds\dy$. Since $|B_m(G)|\le mA$, we have
	\[
	 \int_{\mathcal Z_t}\ind_{\{s\le\rho_m\}}|B_m(G)|\ds\dy
	 \le m\mathcal A_{t\wedge\rho_m}\le m^2
	 \qquad\as
	\]

	If $a<1$, then $p\le a<1$, and the assumption
	$b=\int_{|z|\le1}z\,\nu(\dd z)$ gives
	$B_m(G)=\int_{|Gz|\le m}Gz\,\nu(\dd z)$.
	Since $|Gz|\le m^{1-a}|Gz|^a$ for $|Gz|\le m$, \eqref{eq:mark} gives
	\[
	 \E\int_{\mathcal Z_t\times\Rz}\ind_{\{s\le\rho_m,\ |Gz|\le m\}}
	 |\varphi Gz|\,\dd\mu
	 \le C_m\,\E\int_{\mathcal Z_t}\ind_{\{s\le\rho_m\}}|\varphi|(1+A)\ds\dy
	 <\infty .
	\]
	The right-hand side is finite since $\varphi$ is bounded with bounded
	spatial support and $\mathcal A_{t\wedge\rho_m}\le m$.
	We can therefore write the integral with respect to $\Ntil$ in
	\eqref{eq:stop} as the difference of the corresponding integrals
	with respect to $N$ and $\mu$. By the formula for $B_m(G)$, the
	integral with respect to $\mu$ equals the drift term in \eqref{eq:stop}.
	Hence, on $\{t<\rho_m\}$,
	\[
	 I_t(\varphi)=\int_{\mathcal Z_t\times\Rz}
	 \ind_{\{s\le\rho_m,\ |Gz|\le m\}}\varphi Gz\,\dd N
	 \qquad\as
	\]
	Applying \eqref{eq:poisson} with $r=a$ and then \eqref{eq:mark}
	gives \eqref{eq:weighted}.

	For $(t,x)\in\mathcal Z_S$, set $\varphi=\varphi_0(t,x;\cdot,\cdot)$
	and apply \eqref{eq:weighted} to $\varphi^{(j)}=(\varphi\wedge j)\ind_{\{|y|\le j\}}$.
	By \eqref{eq:diff} and \cite{CKl}*{Theorem~2.3},
	$I_t(\varphi^{(j)})\to w_0(t,x)U(t,x)$
	in probability. Applying Fatou's lemma along a subsequence and
	monotone convergence in \eqref{eq:weighted} gives
	\begin{equation}\label{eq:weighted-U}
	 \E\big[\ind_{\{t<\rho_m\}}|w_0(t,x)U(t,x)|^a\big]
	 \le C_m\E\int_{\mathcal Z_t}\ind_{\{s\le\rho_m\}}
	       \varphi_0(t,x;s,y)^a(1+A)\ds\dy .
	\end{equation}

	Choose $\delta>0$ small enough that \eqref{eq:phi} gives
	\[
	 e^{\delta|x|^2}\varphi_0(t,x;s,y)^a
	 \le C r^{-ad/2}e^{-c'|y|^2-c'|x-y|^2/r},\qquad r=t-s>0 .
	\]
	Here we used $|y|^2\le2|x|^2+2|x-y|^2$ and $r\le S$. Hence
	\[
	 \int_{\mathcal{Z}_S}e^{\delta|x|^2}\varphi_0(t,x;s,y)^a\dt\dx
	 \le C e^{-c'|y|^2}\int_0^S r^{-d(a-1)/2}\,\dd r
	 \le C'e^{-c'|y|^2}
	\]
	since $d(a-1)/2<1$. Multiply \eqref{eq:weighted-U} by $e^{\delta|x|^2}$
	and integrate in $(t,x)$. By Tonelli's theorem and
	$\mathcal A_{S\wedge\rho_m}\le m$,
	\[
	 \E\int_{\mathcal{Z}_S}\ind_{\{t<\rho_m\}}
	       e^{\delta|x|^2}|w_0(t,x)U(t,x)|^a\dt\dx
	 \le C_m\left(\int_{\mathcal{Z}_S} e^{-c'|y|^2}\ds\dy+m\right)<\infty .
	\]
	For $p<a$, use H\"older's inequality with exponents $a/p$ and
	$a/(a-p)$ and the integrability of $e^{-\delta p|x|^2/(a-p)}$ on $\Rd$.
	For $p=a$, since $e^{\delta|x|^2}\ge1$, we have
	\[
	 |w_0(t,x)U(t,x)|^p
	 \le e^{\delta|x|^2}|w_0(t,x)U(t,x)|^a.
	\]
	Since $|D|\le L|U|$,
	\begin{equation}\label{eq:auto}
	 \E\int_{\mathcal{Z}_S}\ind_{\{t<\rho_m\}}|w_0(t,x)D(t,x)|^p\dt\dx
	 <\infty .
	\end{equation}

	\medskip
	\noindent\emph{Step 3.}
	Let $\eta=d(p-1)/2<1$. Since $q>p/(2+2/d-p)$,
	$\eta+d(p-q)/(2q)<1$. Choose $k>d/q$ with $\zeta=\eta+k(p-q)/2<1$.
	We modify the definition of Chong's stopping time \cite{Chong}*{(3.4)}
	by including the endpoint $t$. For integers $M\ge1$, let
	$h_M(y)=M(1+|y|^k)$ and define
	\[
	 \tau_M=\inf\left\{t>0:
	 \int_{(0,t]\times\Rd\times\Rz}\ind_{\{|z|>h_M(y)\}}\,
	 N(\dd s,\dd y,\dd z)\ge1\right\}.
	\]
	By \eqref{eq:nu} and $kq>d$, the same argument as in the proof of
	\cite{Chong}*{Lemma~3.2} shows that each $\tau_M$ is a stopping time
	and $\tau_M\uparrow\infty\ \as$

	We define $\Lambda_M$ by restricting the integral with respect to $N$
	in \eqref{eq:basis} to $1<|z|\le h_M(y)$. For $p\ge1$, writing
	$N=\Ntil+\mu$ in this integral gives
	\begin{align*}
	 \Lambda_M(\dd s,\dd y)&=b_M(y)\ds\dy
	             +\int_{|z|\le h_M(y)}z\,\Ntil(\dd s,\dd y,\dd z),\\
	 b_M(y)&=b+\int_{1<|z|\le h_M(y)}z\,\nu(\dd z).
	\end{align*}
	For $p<1$, the condition $b=\int_{|z|\le1}z\,\nu(\dd z)$ gives
	$\Lambda_M(\dd s,\dd y)=\int_{|z|\le h_M(y)}z\,N(\dd s,\dd y,\dd z)$.
	By \eqref{eq:nu},
	\begin{equation}\label{eq:cut}
	 \int_{|z|\le h_M(y)}|z|^p\,\nu(\dd z)
	 \le C_M(1+|y|)^{k(p-q)},\qquad
	 |b_M(y)|\le C_M(1+|y|)^\ell\quad(p\ge1),
	\end{equation}
	where $\ell=k(1-q)_+$ and $r_+=\max\{r,0\}$. Indeed, for
	$1<|z|\le h_M(y)$ and $r\in\{p,1\}$,
	$|z|^r\le h_M(y)^{(r-q)_+}|z|^q$.
	When $p\ge1$, $\eta\ge0$ and $\zeta<1$, so $\ell\le k(p-q)<2$.

	For a measurable field $Y$ let
	$\mathcal N_\lambda(Y)=\E\int_{\mathcal Z_S}|w_\lambda Y|^p\ds\dy$.
	Fix $\lambda\ge1$ and a predictable $F$ with $\mathcal N_\lambda(F)<\infty$.
	Set
	\[
	 (\mathcal T_M F)(t,x)=\int_{\mathcal Z_t}g_{t-s}(x-y)F(s,y)\,\Lambda_M(\dd s,\dd y).
	\]
	Put $H_{t,x}(s,y,z)=g_{t-s}(x-y)F(s,y)z\ind_{\{|z|\le h_M(y)\}}$.
	By \eqref{eq:k}, \eqref{eq:cut}, Tonelli's theorem and
	$\int_{\Rd}g_{r\theta}(x)^p\dx=C_{d,p}(r\theta)^{-\eta}$, we obtain
	\begin{align}
	 &\int_{\mathcal Z_S}\E\int_{\mathcal Z_t\times\Rz}
	       |w_\lambda(t,x)H_{t,x}(s,y,z)|^p\,\dd\mu\dt\dx \notag\\
	 &\quad\le C_M\E\int_{\mathcal Z_S}|w_\lambda(s,y)F(s,y)|^p(1+|y|)^{k(p-q)}
	       \int_0^{S-s}e^{-p\lambda r-cr|y|^2}r^{-\eta}\,\dd r\ds\dy \notag\\
	 &\quad\le C_M\mathcal N_\lambda(F)
	              \int_0^S e^{-p\lambda r}r^{-\zeta}\,\dd r
	 \le C_M\lambda^{\zeta-1}\mathcal N_\lambda(F),
	 \label{eq:jump}
	\end{align}
	where $C_M$ and $c$ do not depend on $\lambda$.
	Here $(1+|y|)^\beta e^{-cr|y|^2}\le C_{S,\beta}r^{-\beta/2}$
	for $\beta\ge0$ and $0<r\le S$.
	By \eqref{eq:poisson} and \eqref{eq:jump}, the integral
	$Z(t,x)=\int H_{t,x}\,\dd Q_p$ exists for almost every $(t,x)$.
	We set $Z(t,x)=0$ elsewhere and use a predictable modification of $Z$
	as in \cite{ChongVolterra}*{Lemma~6.2, p.~1044}.
	Tonelli's theorem then gives
	$\mathcal N_\lambda(Z)\le C_M\lambda^{\zeta-1}\mathcal N_\lambda(F)$.

	For $p\ge1$, let
	\[
	 V(t,x)=\int_{\mathcal Z_t}g_{t-s}(x-y)b_M(y)F(s,y)\ds\dy .
	\]
	For $r=t-s$ and $\theta=a_t/(a_t+r)$, \eqref{eq:k}, \eqref{eq:cut}
	and $(1+|y|)^\ell e^{-cr|y|^2}\le C r^{-\ell/2}$ give
	\[
	 |w_\lambda(t,x)V(t,x)|
	 \le C_M\int_0^t e^{-\lambda r}r^{-\ell/2}
	     \int_{\Rd}g_{r\theta}(x-\theta y)|(w_\lambda F)(s,y)|\dy\ds .
	\]
	Write $\|\cdot\|_p$ for the $L^p(\Rd)$ norm. For $f\in L^p(\Rd)$,
	the change of variables $\xi=\theta y$ and Young's inequality give
	\begin{align*}
	 \left\|\int_{\Rd}g_{r\theta}(\cdot-\theta y)f(y)\dy\right\|_p
	 &=\theta^{-d}\big\|g_{r\theta}*[f(\cdot/\theta)]\big\|_p\\
	 &\le\theta^{-d}\|f(\cdot/\theta)\|_p
	 =\theta^{-d(1-1/p)}\|f\|_p\le C\|f\|_p,
	\end{align*}
	since $\|g_{r\theta}\|_1=1$ and $\theta\ge a_S/R>0$.
	Applying Minkowski's integral inequality and the spatial estimate
	with $f(y)=|(w_\lambda F)(s,y)|$, we obtain
	\[
	 \|(w_\lambda V)(t,\cdot)\|_p
	 \le C_M\int_0^t e^{-\lambda(t-s)}(t-s)^{-\ell/2}
	     \|(w_\lambda F)(s,\cdot)\|_p\ds .
	\]
	We apply Young's inequality in time to $r\mapsto e^{-\lambda r}r^{-\ell/2}$
	and $s\mapsto\|(w_\lambda F)(s,\cdot)\|_p$, extended by zero outside
	$(0,S)$, and then take the $L^p(\Omega)$ norm. Since $\ell<2$,
	the substitution $h=\lambda r$ gives
	\[
	 \mathcal N_\lambda(V)^{1/p}
	 \le C_M\mathcal N_\lambda(F)^{1/p}
	        \int_0^S e^{-\lambda r} r^{-\ell/2}\,\dd r
	 \le C_M\lambda^{-1+\ell/2}\mathcal N_\lambda(F)^{1/p}.
	\]
	The same bound holds with $b_M F$ replaced by $|b_M F|$.
	Since $\mathcal T_M F=Z$ for $p<1$ and $\mathcal T_M F=Z+V$ for
	$p\ge1$, we obtain for each fixed $M$
	\begin{equation}\label{eq:contraction}
	 \mathcal N_\lambda(\mathcal T_MF)
	 \le \varepsilon_M(\lambda)\mathcal N_\lambda(F),
	 \qquad \lim_{\lambda\to\infty}\varepsilon_M(\lambda)=0 .
	\end{equation}

	Fix $m,M\ge1$ and choose $\lambda$ so that
	$L^p\varepsilon_M(\lambda)<1$ in \eqref{eq:contraction}. Set
	\[
	 \tau=\rho_m\wedge\tau_M,\qquad F(s,y)=\ind_{\{s\le\tau\}}D(s,y).
	\]
	By \eqref{eq:auto}, $\mathcal N_\lambda(F)<\infty$.

	For almost every $(t,x)\in\mathcal{Z}_S$, on $\{t<\tau\}$ we have
	\[
	 U(t,x)=(\mathcal T_M F)(t,x)\qquad\as
	\]
	To see this, restrict $H(s,y)=g_{t-s}(x-y)D(s,y)$ in \eqref{eq:diff}
	to $\{|y|\le j,\ |H|\le j\}$. On $\{t<\tau\}$, the stopping property
	\cite{BichtelerJacod83}*{p.~5, (2.22)} allows us to replace $D$ by $F$.
	Since $t<\tau_M$, every atom $(s,y,z)$ of $N$ with $0<s<t$ satisfies
	$|z|\le h_M(y)$, so replacing $\Lambda$ by $\Lambda_M$ leaves the integral unchanged.
	Let $j\to\infty$ using \cite{CKl}*{Theorem~2.3} for $\Lambda$,
	\eqref{eq:poisson} and \eqref{eq:jump} for the truncated jumps,
	and absolute convergence for the drift when $p\ge1$.

	By \eqref{eq:diff}, $|F|\le L|\mathcal T_M F|$ almost everywhere on
	$\Omega\times\mathcal Z_S$. Hence \eqref{eq:contraction} gives
	\[
	 \mathcal N_\lambda(F)\le L^p\mathcal N_\lambda(\mathcal T_M F)
	 \le L^p\varepsilon_M(\lambda)\mathcal N_\lambda(F).
	\]
	Hence $\mathcal N_\lambda(F)=0$, so $D=0$ almost everywhere on
	$\{(s,y,\omega):0<s<S,\ s\le\tau(\omega)\}$.
	Letting $m=M\to\infty$ and then $S\uparrow T$ along a sequence gives
	$D=0$ almost everywhere on $\Omega\times\mathcal Z_T$.

	For each $(t,x)\in(0,T]\times\Rd$, the integrand
	$H(s,y)=g_{t-s}(x-y)D(s,y)$ in \eqref{eq:diff} vanishes
	$\Prob\otimes\dd s\otimes\dd y$-almost everywhere.
	Every $\xi\in\mathcal E$ with $|\xi|\le|H|$ also vanishes almost
	everywhere, so \eqref{eq:basis} gives $\int\xi\,\dd\Lambda=0\ \as$
	Hence $\|H\|_{\Lambda,0}=0$, and \eqref{eq:diff} gives $U(t,x)=0\ \as$
	Since $T>0$ was arbitrary, this proves Theorem~\ref{thm:main}. \qed

	\medskip
	\noindent\textbf{Chong's condition does not imply \eqref{eq:comparison} for $d\ge2$.}
	Let $z_n=2^{-n^3}$ for $n\ge1$ and set
	$\nu=\sum_{n\ge1}2^{n^2-1}(\delta_{z_n}+\delta_{-z_n})$.
	Since $\int_{\Rz}|z|^r\,\nu(\dd z)=\sum_{n\ge1}2^{n^2-rn^3}<\infty$
	for every $r>0$, Chong's condition holds with $p=q=1$.
	Set $r_n=2^nz_n$. For $n\ge2$, $z_n<r_n<z_{n-1}$, so
	\[
	 r_n^{-a}M_a(r_n)\ge 2^{n^2-an},\qquad
	 r_n^{-2}M_2(r_n)
	 =\sum_{j<n}2^{j^2}+r_n^{-2}\sum_{j\ge n}2^{j^2-2j^3}
	 \le C\,2^{n^2-2n}.
	\]
	Each sum is at most twice its largest term, at $j=n-1$ and $j=n$,
	respectively. Hence for $0<a<2$,
	\[
	 \frac{M_a(r_n)}{r_n^{a-2}M_2(r_n)}
	 \ge C^{-1}2^{(2-a)n}\longrightarrow\infty.
	\]
	For $d\ge2$, we have $1+2/d\le2$, so \eqref{eq:comparison} fails
	for every $a\in[p,1+2/d)$ in Theorem~\ref{thm:main}.

	\medskip
	\noindent\textbf{Formal verification.}
	For the pure-jump noise in \eqref{eq:basis}, the Lean project
	\href{https://github.com/JuanJimenez961/uniqueness-SHE-levy}{\texttt{uniqueness-SHE-levy}} proves Theorem~\ref{thm:main} and
	Corollary~\ref{cor:stable} in
	\texttt{uniqueness\_daniell} and \texttt{corollary\_1\_2\_daniell},
	respectively. In the library
	\href{https://github.com/JuanJimenez961/levy-integration-lean}{\texttt{levy-integration-lean}},
	\texttt{Noise.daniell\_criterion} gives the integrability criterion for
	this noise. The theorem \texttt{Noise.extension\_iff\_canonical}
	identifies the integral defined by approximation in the Daniell mean
	with the L\'evy--It\^o integral.

	\medskip
	\noindent\textbf{Use of artificial intelligence.}
	AI tools were used to check the mathematical arguments and to suggest
	and revise wording, and to assist with the formal verification in
	Lean, which was carried out under the author's direction. The author
	wrote the manuscript and takes full responsibility for the text,
	proofs and references.

	\phantomsection


\addcontentsline{toc}{section}{References}
	\begin{bibdiv}
		\begin{biblist}
			\small
			\bib{BalanWave}{article}{
				author={Balan, R.},
				title={Stochastic wave equation with L\'evy white noise},
				journal={ALEA Lat. Am. J. Probab. Math. Stat.},
				volume={20},
				number={1},
				date={2023},
				pages={463--496},
				doi={10.30757/ALEA.v20-16},
			}
			\bib{BCL}{article}{
				author={Berger, Q.},
				author={Chong, C.},
				author={Lacoin, H.},
				title={The stochastic heat equation with multiplicative L\'evy noise: existence, moments, and intermittency},
				journal={Comm. Math. Phys.},
				volume={402},
				number={3},
				date={2023},
				pages={2215--2299},
				doi={10.1007/s00220-023-04768-9},
			}
			\bib{BichtelerJacod83}{incollection}{
				author={Bichteler, K.},
				author={Jacod, J.},
				title={Random measures and stochastic integration},
				book={
					title={Theory and Application of Random Fields},
					editor={Kallianpur, G.},
					series={Lecture Notes in Control and Information Sciences},
					volume={49},
					publisher={Springer},
					address={Berlin},
					date={1983},
				},
				pages={1--18},
				doi={10.1007/BFb0044678},
			}
			\bib{BCJR}{article}{
				author={Bod\'o, G.},
				author={Cox, S.},
				author={Jakubowski, A.},
				author={Riedle, M.},
				title={Stochastic evolution equations driven by arbitrary cylindrical L\'evy processes},
				date={2026},
				status={Preprint},
				eprint={arXiv:2605.13727},
			}
			\bib{ChongVolterra}{article}{
				author={Chong, C.},
				title={L\'evy-driven Volterra equations in space and time},
				journal={J. Theoret. Probab.},
				volume={30},
				number={3},
				date={2017},
				pages={1014--1058},
				doi={10.1007/s10959-015-0662-4},
			}
			\bib{Chong}{article}{
				author={Chong, C.},
				title={Stochastic PDEs with heavy-tailed noise},
				journal={Stochastic Process. Appl.},
				volume={127},
				number={7},
				date={2017},
				pages={2262--2280},
				doi={10.1016/j.spa.2016.10.011},
			}
			\bib{CDH19}{article}{
				author={Chong, C.},
				author={Dalang, R. C.},
				author={Humeau, T.},
				title={Path properties of the solution to the stochastic heat equation with L\'evy noise},
				journal={Stoch. Partial Differ. Equ. Anal. Comput.},
				volume={7},
				number={1},
				date={2019},
				pages={123--168},
				doi={10.1007/s40072-018-0124-y},
			}
			\bib{CKl}{article}{
				author={Chong, C.},
				author={Kl\"uppelberg, C.},
				title={Integrability conditions for space--time stochastic integrals: Theory and applications},
				journal={Bernoulli},
				volume={21},
				number={4},
				date={2015},
				pages={2190--2216},
				doi={10.3150/14-BEJ640},
			}
			\bib{Jimenez}{article}{
				author={Jim\'enez, J. J.},
				title={Stochastic wave equation with heavy-tailed noise: Uniqueness of solutions and past light-cone property},
				journal={Stochastic Process. Appl.},
				volume={178},
				date={2024},
				note={Article 104479},
				doi={10.1016/j.spa.2024.104479},
			}
			\bib{Mytnik}{article}{
				author={Mytnik, L.},
				title={Stochastic partial differential equation driven by stable noise},
				journal={Probab. Theory Related Fields},
				volume={123},
				number={2},
				date={2002},
				pages={157--201},
				doi={10.1007/s004400100180},
			}
			\bib{YZ}{article}{
				author={Yang, X.},
				author={Zhou, X.},
				title={Pathwise uniqueness for an SPDE with H\"older continuous coefficient driven by $\alpha$-stable noise},
				journal={Electron. J. Probab.},
				volume={22},
				date={2017},
				pages={1--48},
				note={Paper No. 4},
				doi={10.1214/16-EJP23},
			}
		\end{biblist}
	\end{bibdiv}
\end{document}